\documentclass[a4paper,12pt]{article}
\usepackage{amssymb}
\usepackage{amsthm}
\usepackage[dvips]{graphicx}
\usepackage{amsmath}
\usepackage{fancyhdr}
\usepackage[all,cmtip]{xy}
\usepackage{stmaryrd,comment}
\usepackage{url}

\theoremstyle{plain}
\newtheorem{theorem}{Theorem}

\newtheorem{lemma}[theorem]{Lemma}

\newtheorem*{iwasawa}{Iwasawa's $\mu=0$ conjecture}
\newtheorem*{greenberg}{Greenberg's conjecture}

\theoremstyle{remark}

\newtheorem{remark}[theorem]{\bf Remark}
\newtheorem{example}[theorem]{\bf Example}

\newtheorem*{useofai}{\sc Use of AI}
\newtheorem*{acknowledgements}{\sc Acknowledgements}

\newcommand{\Z}{\mathbb{Z}}
\newcommand{\Q}{\mathbb{Q}}

\newcommand{\F}{\mathbb{F}}
\newcommand{\D}{\dim_{\mathbb{F}_2}}
\newcommand{\Dp}{\dim_{\mathbb{F}_p}}
\newcommand{\G}[2]{\mathrm{Gal}(#1/#2)}
\newcommand{\Ker}{\operatorname{Ker}}

\renewcommand{\baselinestretch}{1.08}

\newenvironment{reference}{%

\begin{flushleft}\normalsize{\textsc{References}}\end{flushleft}%
\begin{enumerate}\setlength{\itemsep}{-5pt}\small
}{\end{enumerate}}

\makeatletter
\@addtoreset{equation}{section}
\makeatother

\makeatletter
\renewcommand{\section}{%
\@startsection{section}{1}{\z@}%
{3.5ex \@plus -1ex \@minus -.2ex}%
{2.3ex \@plus.2ex}%
{\reset@font\normalsize\scshape}}

\makeatother

\makeatletter
\renewcommand{\subsection}{%
\@startsection{subsection}{2}{\z@}%
{-3.5ex \@plus -1ex \@minus -.2ex}%
{-2.3ex \@plus.2ex}%
{\reset@font\normalsize\scshape}}
\makeatother

\usepackage[OT2,T1]{fontenc}
\DeclareSymbolFont{cyrletters}{OT2}{wncyr}{m}{n}
\DeclareMathSymbol{\Sha}{\mathalpha}{cyrletters}{"58}

\title{\vspace*{-22mm}
\large{\textbf{
An infinite family of cyclic fields of degree $p$ with $\lambda_p=\mu_p=0$
\\
}}
\footnotetext{2020 Mathematics Subject Classification: 
11R23.}
\footnotetext{Key words: 
Iwasawa theory; Iwasawa invariants; Greenberg's conjecture. 
}
}

\author{
\textsc{\normalsize Manabu Ozaki}
\and
\textsc{\normalsize Yuito Saito}
}

\date{}

\begin{document}
{\renewcommand{\baselinestretch}{1.05} \maketitle}

\vspace*{-11mm}
\renewcommand{\abstractname}{}
{\renewcommand{\baselinestretch}{1.05}
\begin{abstract}{\small 
\noindent\textsc{Abstract.}
For any prime number $p$, we construct infinite families of totally real cyclic fields $k$ of degree $p$ with arbitrarily large $p$-rank of the class group for which both Iwasawa invariants $\lambda_p(k)$ and $\mu_p(k)$ vanish.
}\end{abstract}}

\section{Introduction}

Let $k_\infty/k$ be a $\Z_p$-extension of a number field $k$, where $p$ is a prime number.
For each integer $n\geq 0$, let $A_n$ denote the $p$-primary part of the ideal class group of the $n$-th layer of $k_\infty/k$.
Iwasawa's class number formula \cite{Iwa59} asserts that there exist constants $\lambda(k_\infty/k), \, \mu(k_\infty/k) \in \Z_{\geq 0} $ and $ \nu(k_\infty/k) \in \Z$, called the Iwasawa invariants, such that
\[
\#A_n=p^{\lambda(k_\infty/k)n+\mu(k_\infty/k)p^n +\nu(k_\infty/k)}
\]
holds for sufficiently large $n$.
The following are two major vanishing conjectures concerning Iwasawa invariants.

\begin{iwasawa}
For any cyclotomic $\Z_p$-extension $k_\infty/k$, we have $\mu(k_\infty/k)=0$.
\end{iwasawa}

\begin{greenberg}
For any cyclotomic $\Z_p$-extension $k_\infty/k$ over a totally real number field $k$, we have $\lambda(k_\infty/k) = \mu(k_\infty/k) = 0$.
\end{greenberg}

\noindent Here, the cyclotomic $\Z_p$-extension of $k$ is the unique $\Z_p$-extension of $k$ contained in $\bigcup_{n\geq 1}k(\zeta_{p^n})$, where $\zeta_n$ denotes a primitive $n$-th root of unity.
Both conjectures remain open in general.
However, Iwasawa's $\mu=0$ conjecture is known to hold when $k/\Q$ is an abelian extension, by the theorem of Ferrero and Washington \cite{FW79}.

In this paper, we study the vanishing of the Iwasawa invariants $\lambda_p(k):=\lambda(k_\infty/k)$ and $\mu_p(k):=\mu(k_\infty/k)$ for the cyclotomic $\Z_p$-extensions $k_\infty/k$ of totally real cyclic fields $k$ of degree $p$. 
The first author \cite{Oza09} constructed such fields $k$ with $\lambda_p(k)=\mu_p(k)=0$ and arbitrarily large $p$-rank of the associated Iwasawa module. 
However, the $p$-rank of the class group of $k$ is $1$ in his construction.
For $p=2$, the second author \cite{Sai26} constructed an infinite family of real quadratic fields $k$ with $\lambda_2(k)=\mu_2(k)=0$ and class groups of $2$-rank $3$.
For odd $p$, Yamamoto \cite{Yam01} (see also \cite{MY20}) constructed infinite families of cyclic fields $k$ of degree $p$ with $\lambda_p(k)=\mu_p(k)=0$ and class groups of $p$-rank $p-1$.
We construct infinite families of such fields with arbitrarily large $p$-rank of the class group for any fixed prime number $p$.

Our main theorem is the following.

\begin{theorem}\label{th}
Let $p$ be a prime number and $r\geq 1$ an integer.
Then there exist infinitely many totally real cyclic fields $k$ of degree $p$ such that the conductor of $k$ has exactly $r+1$ distinct prime factors, $\Dp A_0/pA_0=r$, and $\lambda_p(k)=\mu_p(k)=0$.
\end{theorem}

\begin{remark}
The $p$-rank of the ideal class group is also relevant to the study of non-abelian unramified extensions.
Theorem~\ref{th} and the theorem of Golod and Shafarevich \cite[Theorem (10.10.5)]{NSW} imply that, for any prime $p$, there exist infinitely many totally real cyclic fields $k$ of degree $p$ with an infinite $p$-class field tower and $\lambda_p(k)=\mu_p(k)=~0$.
\end{remark}

We choose $k$ so that $p$ is inert in $k/\Q$ and show that $A_0$ capitulates in the $r$-th layer of $k_\infty/k$.
Then $\lambda_p(k)=\mu_p(k)=0$ by Greenberg's theorem \cite[Theorem~1]{Gre76}.

\section{Proof of Theorem~\ref{th}}

Let $p$ be a prime number and $r \geq 1$ an integer.
For each $n\geq 0$, let $\Q_n$ denote the $n$-th layer of the cyclotomic $\Z_p$-extension $\Q_\infty/\Q$ and $E_n$ the unit group of $\Q_n$.
Put
\[
B_n:= \Q_n(\zeta_{2p}),\qquad
U_n:= E_n/(\langle-1\rangle E_n^p).
\]

Let $p_0,\ldots,p_r$ be distinct prime numbers different from $p$ satisfying the following three assumptions:

\medskip
\noindent \textbf{Assumption I.}
For $0\leq i\leq r$, the prime $p_i$ splits completely in $B_i/\Q$ but not in $B_{i+1}/\Q$.

\medskip
\noindent Then, for each $i$, the decomposition field of $p_i$ in the cyclotomic $\Z_p$-extension $\Q_\infty/\Q$ is $\Q_i$.

\medskip
\noindent \textbf{Assumption II.}
The natural map
\[
U_i\longrightarrow \bigoplus_{\mathfrak{P}\mid p_i:\,\textup{prime of $\Q_i$}} \kappa_{\mathfrak{P}}^\times/(\kappa_{\mathfrak{P}}^\times)^p
\]
is the zero map if $0\leq i\leq r-1$ and is injective if $i=r$, where $\kappa_{\mathfrak{P}}$ denotes the residue field of $\mathfrak{P}$.

\medskip
\noindent 
By Assumption I, we have $p_i\equiv 1\pmod{2p}$ for $0\leq i\leq r$.
Hence the above map is well-defined.
Moreover, there exists a unique subfield $C_i$ of $\Q(\zeta_{p_i})$ of degree $p$ over $\Q$, which is totally real.

\medskip
\noindent \textbf{Assumption III.}
For $1\leq i\leq r$, $p_i$ is inert in $C_{i-1}/\Q$ and, for $0\leq j\leq i-2$, splits completely in $C_j/\Q$.

\medskip
Let $k$ be a cyclic field of degree $p$ satisfying the following three conditions:
\begin{itemize}
\item  $k \subseteq C_0\cdots C_r$.
\item  $p_0,\ldots,p_r$ are ramified in $k/\Q$.
\item  $p$ is inert in $k/\Q$.
\end{itemize}
We will prove in Lemma~\ref{exist} that there are infinitely many $(r+1)$-tuples $(p_0,\ldots,p_r)$ of prime numbers satisfying Assumptions I--III and that such a field $k$ exists for each tuple.
Since all the $C_i$ are totally real, $k$ is totally real.
Since the conductor of $k$ is $p_0\cdots p_r$, we have $k\cap\Q_\infty=\Q$.
Put $k_\infty:=k\Q_\infty$, $k_n:=k\Q_n$, and
\[
\Delta:=\G{k}{\Q}\simeq\G{k_n}{\Q_n},\qquad
\Gamma_n:=\G{k_n}{k}\simeq\G{\Q_n}{\Q}.
\]
For a group $G$ acting on a module $M$, we denote by $M^G$ the submodule of $G$-invariant elements of $M$.
Let $I_{\Gamma_n}$ be the augmentation ideal of $\F_p[\Gamma_n]$ and put
\[
N_{\Gamma_n}:=\sum_{\gamma\in\Gamma_n}\gamma\in\F_p[\Gamma_n].
\]
We note that $\F_p[\Gamma_n]$ is a local ring with maximal ideal $I_{\Gamma_n}$, that any nonzero ideal of $\F_p[\Gamma_n]$ contains $N_{\Gamma_n}$, and that
\[
D^{\Gamma_n}=N_{\Gamma_n}D
\]
for any free $\F_p[\Gamma_n]$-module $D$.
We include the infinite primes when considering ramification.
Denote by $L_n$ the maximal unramified abelian $p$-extension over $k_n$ and put $X_n:=\G{L_n}{k_n}$ for each $n\geq 0$.
By class field theory, we have $X_n\simeq A_n$ via the Artin map.
We regard $X_n$ as a $\Z_p[\Delta\times\Gamma_n]$-module via conjugation.
Let $\sigma$ be a generator of $\Delta$.
Since the class number of $\Q_n$ is prime to $p$ (see \cite[Theorem~10.4]{Was}), we have
\[
(1+\sigma+\cdots+\sigma^{p-1})X_n=0.
\]
Hence $X_n^\Delta$ and $X_n/(\sigma-1)X_n$ are elementary abelian $p$-groups of the same order.
Let $F_n$ be the maximal elementary abelian $p$-extension over $\Q_n$ unramified outside the primes lying above $p_0,\ldots,p_r$.
Let $D_{i,n}\subseteq X_n$ be the subgroup generated by the decomposition groups at the primes of $k_n$ lying above $p_i$ for $0\leq i\leq r$.
Since these primes are totally ramified in $k_n/\Q_n$, we have $D_{i,n}\subseteq X_n^\Delta$.

\begin{lemma}\label{unit}
\begin{enumerate}
\item[\rm (1)]
For $n\geq 0$, $U_n\simeq I_{\Gamma_n}$ as $\F_p[\Gamma_n]$-modules.

\item[\rm (2)]
For $0\leq i\leq r$ and $n\geq 0$,
\[
\bigoplus_{\mathfrak{P}\mid p_i:\,\textup{prime of $\Q_n$}} \kappa_{\mathfrak{P}}^\times/(\kappa_{\mathfrak{P}}^\times)^p \simeq \F_p[\Gamma_n/\Gamma_n^{p^{\min\{i,n\}}}]
\]
as $\F_p[\Gamma_n]$-modules.

\item[\rm (3)]
For $0\leq n\leq m$, the natural map $U_n\to U_m$ is injective.
\end{enumerate}
\end{lemma}

\begin{proof}
(1)\,
First, we suppose that $p=2$.
It is well known that the cyclotomic unit
\[
\eta_n:=\zeta_{2^{n+2}}^{-2}\frac{1-\zeta_{2^{n+2}}^5}{1-\zeta_{2^{n+2}}} \in E_n
\]
satisfies $N_{\Q_n/\Q}(\eta_n) =-1$.
Since $-1\notin E_n^2$ and any nonzero ideal of $\F_2[\Gamma_n]$ contains $N_{\Gamma_n}$, the $\F_2[\Gamma_n]$-homomorphism
\[
\F_2[\Gamma_n]\longrightarrow E_n/E_n^2,\qquad 1\longmapsto\eta_n\bmod E_n^2
\]
is injective, and hence it is an isomorphism by comparing dimensions.
Under this isomorphism, the class of $-1$ corresponds to $N_{\Gamma_n}$.
Thus
\[
U_n\simeq\F_2[\Gamma_n]/\F_2N_{\Gamma_n}\simeq I_{\Gamma_n}.
\]
Next, we suppose that $p$ is odd.
Let $E_n'$ be the group of $p$-units of $\Q_n$ and put
\[
\varpi_n:=N_{B_n/\Q_n}(1-\zeta_{p^{n+1}}).
\]
Then $\varpi_n$ generates the unique prime of $\Q_n$ lying above $p$ and satisfies $N_{\Q_n/\Q}(\varpi_n) =p$.
Since $\Q_n/\Q$ is a totally real Galois extension and $p$ is odd, $p\not \in (\Q_n^\times)^p$.
Thus, as in the case $p=2$, the $\F_p[\Gamma_n]$-homomorphism
\[
\F_p[\Gamma_n]\longrightarrow E_n'/(E_n')^p,\qquad
1\longmapsto\varpi_n\bmod(E_n')^p
\]
is injective, and hence it is an isomorphism by comparing dimensions.
Let $v$ be the normalized valuation at the unique prime of $\Q_n$ lying above $p$.
Under this isomorphism, the map $v\bmod p:E_n'/(E_n')^p\to\F_p$ corresponds to the augmentation map.
Thus
\[
U_n=E_n/E_n^p
\simeq\Ker\left(E_n'/(E_n')^p\xrightarrow{v\bmod p}\F_p\right)
\simeq I_{\Gamma_n}.
\]

(2)\,
By Assumption I, the decomposition group of a prime $\mathfrak{P}$ of $\Q_n$ lying above $p_i$ is $\Gamma_n^{p^{\min\{i,n\}}}$.
Since $p_i\equiv 1\pmod p$, this group acts trivially on $\kappa_{\mathfrak{P}}^\times/(\kappa_{\mathfrak{P}}^\times)^p$.
Thus the assertion follows.

(3)\,
If $p=2$, the proof of (1) shows that any nonzero $\F_2[\Gamma_n]$-submodule of $E_n/E_n^2$ contains the class of $-1$.
Since $-1\notin(\Q_m^\times)^2$, the natural map $E_n/E_n^2\to E_m/E_m^2$ is injective.
Hence $E_n\cap E_m^2=E_n^2$, and thus $E_n\cap\langle-1\rangle E_m^2=\langle-1\rangle E_n^2$.
This proves the assertion.
If $p$ is odd, we have $\Q_n^\times\cap(\Q_m^\times)^p = (\Q_n^\times)^p$ since $\Q_m/\Q_n$ is a totally real Galois extension.
Hence $E_n\cap E_m^p=E_n^p$, which proves the assertion.
\end{proof}

For a number field $K$, let $\mathcal{O}_K$ be the ring of integers of $K$.
For a finite abelian extension $L/K$ and a nonzero ideal $\mathfrak{a}$ of $\mathcal{O}_K$ prime to the ramified primes in $L/K$, let $(\mathfrak{a},L/K) \in\G{L}{K}$ be the Artin symbol of $\mathfrak{a}$.

\begin{lemma}\label{class}
\begin{enumerate}
\item[\rm (1)]
For $0\leq n\leq r$,
\[
\Dp X_n^\Delta=\frac{p^n-1}{p-1}+(r-n)p^n.
\]

\item[\rm (2)]
For $0\leq n\leq r-1$,
\[
\sum_{i=n+1}^r D_{i,n}\simeq \F_p[\Gamma_n]^{\oplus(r-n)}
\]
as $\F_p[\Gamma_n]$-modules.

\item[\rm (3)]
For $0\leq i\leq r$, let $\mathfrak{p}_i$ be the unique prime ideal of $k$ lying above $p_i$.
Then
\[
X_0=\sum_{i=1}^r\Z(\mathfrak{p}_i,L_0/k)\simeq(\Z/p\Z)^{\oplus r}.
\]
\end{enumerate}
\end{lemma}

\begin{proof}
(1)\,
Suppose that $0\leq n\leq r$.
By the definition of $F_n$, we have $k_n\subseteq F_n$.
Since the inertia groups at the primes above $p_i$ in $F_n/\Q_n$ are cyclic of order $p$, we see that $F_n/k_n$ is unramified, and hence $F_n\subseteq L_n$.
The inertia group at a prime above $p_0$ in $L_n/\Q_n$ has order $p$ and maps isomorphically onto $\Delta$.
Thus the abelianization of $\G{L_n}{\Q_n}$ is isomorphic to $X_n/(\sigma-1)X_n\oplus\Delta$, which is elementary abelian.
Hence the maximal abelian subextension of $L_n/\Q_n$ is $F_n/\Q_n$, and we have $\G{F_n}{k_n}\simeq X_n/(\sigma-1)X_n$.
Put
\[
\mathcal{K}_n:=\bigoplus_{i=0}^r\bigoplus_{\mathfrak{P}\mid p_i:\,\textup{prime of $\Q_n$}}\kappa_{\mathfrak{P}}^\times/(\kappa_{\mathfrak{P}}^\times)^p.
\]
Since the class number of $\Q_n$ is prime to $p$, it follows from Assumption I and class field theory that the following sequence is exact:
\begin{equation}\label{eray}
U_n\longrightarrow \mathcal{K}_n\longrightarrow\G{F_n}{\Q_n}\longrightarrow 0.
\end{equation}
By Assumption I, $p_r$ splits completely in $\Q_r/\Q$.
Hence, by Assumption II and Lemma~\ref{unit} (3), the map
\[
U_n\longrightarrow
\bigoplus_{\mathfrak{P}\mid p_r:\,\textup{prime of $\Q_n$}}
\kappa_{\mathfrak{P}}^\times/(\kappa_{\mathfrak{P}}^\times)^p
\]
is injective for $0\leq n\leq r$.
It follows from \eqref{eray} and Lemma~\ref{unit} (1), (2) that
\begin{align*}
\Dp\G{F_n}{\Q_n}&=\Dp \mathcal{K}_n-\Dp U_n\\
&=\sum_{i=0}^r p^{\min\{i,n\}}-(p^n-1)\\
&=\frac{p^n-1}{p-1} +(r-n)p^n+1.
\end{align*}
Hence we have
\begin{align*}
\Dp X_n^\Delta
&=\Dp X_n/(\sigma-1)X_n\\
&=\Dp\G{F_n}{k_n}\\
&=\Dp\G{F_n}{\Q_n}-1\\
&=\frac{p^n-1}{p-1}+(r-n)p^n.
\end{align*}

(2)\,
Suppose that $0\leq n\leq r-1$.
For $n\leq j\leq r-1$, let $\Q_n(p_j)/\Q_n$ be the maximal elementary abelian $p$-extension unramified outside the primes lying above $p_j$.
By Assumptions I and II, the reduction map from $U_n$ at the primes above $p_j$ is the zero map, since $E_n\subseteq E_j$ and $p_j$ splits completely in $\Q_j/\Q$.
Since the class number of $\Q_n$ is prime to $p$, it follows from class field theory that the following sequence is exact:
\begin{equation}\label{eray2}
U_n\xrightarrow{\,\,\,\, 0\,\,\,\,}
\bigoplus_{\mathfrak{P}\mid p_j:\,\textup{prime of $\Q_n$}}
\kappa_{\mathfrak{P}}^\times/(\kappa_{\mathfrak{P}}^\times)^p
\longrightarrow\G{\Q_n(p_j)}{\Q_n}\longrightarrow 0.
\end{equation}
By \eqref{eray2} and Lemma~\ref{unit} (2), we have
\[
\G{\Q_n(p_j)}{\Q_n}
\simeq\bigoplus_{\mathfrak{P}\mid p_j: \,\textup{prime of $\Q_n$}}
\kappa_{\mathfrak{P}}^\times/(\kappa_{\mathfrak{P}}^\times)^p
\simeq \F_p[\Gamma_n]
\]
as $\F_p[\Gamma_n]$-modules.
Each $\Q_n(p_j)/\Q_n$ is unramified outside the primes above $p_j$.
Moreover, the primes above $p_r$ are totally ramified in $k_n/\Q_n$.
Since the class number of $\Q_n$ is prime to $p$, the restriction maps induce the isomorphisms
\begin{align*}
\G{\Q_n(p_n)\Q_n(p_{n+1})\cdots&\Q_n(p_{r-1})k_n}{k_n}\\
&\simeq  \G{\Q_n(p_n)\Q_n(p_{n+1})\cdots\Q_n(p_{r-1})}{\Q_n}\\
&\simeq  \bigoplus_{j=n}^{r-1}\G{\Q_n(p_j)}{\Q_n}.
\end{align*}
We recall that $F_n/k_n$ is unramified.
Hence, by the definition of $F_n$, we have
\[
\Q_n(p_n)\Q_n(p_{n+1})\cdots\Q_n(p_{r-1})k_n\subseteq F_n \subseteq L_n.
\]
The restriction maps induce a surjective $\Z_p[\Gamma_n]$-homomorphism
\[
\varphi_n:X_n\twoheadrightarrow Y_n:=\bigoplus_{j=n}^{r-1}\G{\Q_n(p_j)}{\Q_n} \simeq\F_p[\Gamma_n]^{\oplus(r-n)}.
\]
For $n\leq j\leq r-1$, we have $C_j\Q_n\subseteq\Q_n(p_j)$ and $C_j\cap\Q_n=\Q$.
Since $C_j\Q_n/\Q$ is abelian, the restriction maps induce a surjective homomorphism
\[
Y_n/I_{\Gamma_n}Y_n\twoheadrightarrow   \bigoplus_{j=n}^{r-1}\G{C_j}{\Q}.
\]
Since $Y_n\simeq\F_p[\Gamma_n]^{\oplus(r-n)}$, we have
\[
\Dp Y_n/I_{\Gamma_n}Y_n
=r-n
=\Dp\left( \bigoplus_{j=n}^{r-1}\G{C_j}{\Q} \right).
\]
Thus the above homomorphism is an isomorphism.
Let $\overline{\varphi}_n$ be the composite map
\[
X_n\overset{\varphi_n}{\longrightarrow}Y_n\longrightarrow Y_n/I_{\Gamma_n}Y_n
\simeq \bigoplus_{j=n}^{r-1}\G{C_j}{\Q}.
\]
For $n+1\leq i\leq r$ and $n\leq j<i$, since $p_i$ splits completely in $\Q_n/\Q$ and is totally ramified in $k/\Q$, the image of the Artin symbol of any prime of $k_n$ above $p_i$ in $\G{C_j}{\Q}$ is $(p_i,C_j/\Q)$.
Hence, by Assumption III, $\overline{\varphi}_n(D_{i,n})$ is mapped surjectively onto $\G{C_{i-1}}{\Q}$ and trivially to $\G{C_j}{\Q}$ for $n\leq j\leq i-2$.
By descending induction on $i$, we see that
\[
\overline{\varphi}_n\left(\sum_{s=i}^r D_{s,n}\right)=\bigoplus_{j=i-1}^{r-1}\G{C_j}{\Q}
\]
for $n+1\leq i\leq r$.
Taking $i=n+1$, we obtain
\[
Y_n=\varphi_n\left(\sum_{i=n+1}^r D_{i,n}\right)+I_{\Gamma_n}Y_n.
\]
By Nakayama's lemma over $\F_p[\Gamma_n]$, we have
\[
\varphi_n\left(\sum_{i=n+1}^r D_{i,n}\right)=Y_n.
\]
On the other hand, since $D_{i,n}\subseteq X_n^\Delta$ is generated by the Artin symbols of the $p^n$ primes of $k_n$ above $p_i$ for $i>n$, we have
\[
\Dp\left(\sum_{i=n+1}^r D_{i,n}\right)\leq\sum_{i=n+1}^r\Dp D_{i,n}\leq(r-n)p^n=\Dp Y_n.
\]
Therefore the restriction of $\varphi_n$ to $\sum_{i=n+1}^r D_{i,n}$ is an isomorphism, and hence
\[
\sum_{i=n+1}^r D_{i,n}\simeq \F_p[\Gamma_n]^{\oplus(r-n)}.
\]

(3)\,
By (1) and the proof of (2), we have
\[
\Dp X_0/(\sigma-1)X_0 = \Dp X_0^\Delta=r = \Dp Y_0.
\]
Since $\Delta$ acts trivially on $Y_0$, we have $(\sigma-1)X_0\subseteq\Ker\varphi_0$.
Hence $\varphi_0$ induces a surjective homomorphism $X_0/(\sigma-1)X_0\twoheadrightarrow Y_0$, which is an isomorphism by comparing dimensions.
Thus $\Ker\varphi_0=(\sigma-1)X_0$.
By the proof of (2), we have
\[
\varphi_0\left(\sum_{i=1}^r D_{i,0}\right)=Y_0.
\]
Therefore we obtain
\[
X_0=\sum_{i=1}^r D_{i,0}+(\sigma-1)X_0.
\]
By Nakayama's lemma over $\Z_p[\Delta]$, we have
\[
X_0=\sum_{i=1}^r D_{i,0}.
\]
The assertion follows from (2) and the definition of $D_{i,0}$.
\end{proof}

\begin{lemma}\label{relation}
\begin{enumerate}
\item[\rm (1)]
For $1\leq n\leq r-1$,
\[
(\mathfrak{p}_n\mathcal{O}_{k_n},L_n/k_n) \in\sum_{i=n+1}^r\Z(\mathfrak{p}_i\mathcal{O}_{k_n},L_n/k_n).
\]

\item[\rm (2)]
For $1\leq n\leq r-1$,
\[
(\mathfrak{p}_n\mathcal{O}_{k_r},L_r/k_r) \in\Z(\mathfrak{p}_r\mathcal{O}_{k_r},L_r/k_r).
\]
\end{enumerate}
\end{lemma}

\begin{proof}
(1)\,
Suppose that $1\leq n\leq r-1$.
Let $\mathfrak{P}_n$ be a prime of $k_n$ lying above $p_n$.
It follows from Lemma~\ref{class} (1) and (2) that
\[
\Dp\left(X_n^\Delta \Bigg/ \sum_{i=n+1}^r D_{i,n}\right)
=\frac{p^n-1}{p-1}<p^n
=\Dp \F_p[\Gamma_n].
\]
Hence the annihilator
\[
\operatorname{Ann}_{\F_p[\Gamma_n]}
\left(
(\mathfrak{P}_n,L_n/k_n) \mod \left( \sum_{i=n+1}^r D_{i,n} \right)
\right)
\]
is nonzero, and therefore contains $N_{\Gamma_n}$.
Since $\mathfrak{p}_i$ splits completely in $k_n/k$ for $n\leq i\leq r$, we obtain
\[
(\mathfrak{p}_n\mathcal{O}_{k_n},L_n/k_n)
=N_{\Gamma_n}(\mathfrak{P}_n,L_n/k_n)
\in\left(\sum_{i=n+1}^r D_{i,n}\right)^{\Gamma_n}.
\]
By Lemma~\ref{class} (2), we have
\[
\left(\sum_{i=n+1}^r D_{i,n}\right)^{\Gamma_n}
=N_{\Gamma_n}\left(\sum_{i=n+1}^r D_{i,n}\right)
=\sum_{i=n+1}^r\Z(\mathfrak{p}_i\mathcal{O}_{k_n},L_n/k_n),
\]
which proves (1).

(2)\,
By applying the lifting maps $A_n\to A_r$ to the relations in (1) and using descending induction on $n$, we obtain the assertion.
\end{proof}

\begin{lemma}\label{cap}
\[
(\mathfrak{p}_r\mathcal{O}_{k_r},L_r/k_r)=1.
\]
\end{lemma}

\begin{proof}
Let $\mathfrak{P}_r$ be a prime of $k_r$ lying above $p_r$.
By Lemma~\ref{class} (1), we obtain
\[
\Dp X_r^\Delta=\frac{p^r-1}{p-1}<p^r=\Dp\F_p[\Gamma_r].
\]
Hence we have $\operatorname{Ann}_{\F_p[\Gamma_r]} \left((\mathfrak{P}_r,L_r/k_r)\right)\ne 0$.
This annihilator contains $N_{\Gamma_r}$.
Since $\mathfrak{p}_r$ splits completely in $k_r/k$, we obtain
\[
(\mathfrak{p}_r\mathcal{O}_{k_r},L_r/k_r)
=N_{\Gamma_r}(\mathfrak{P}_r,L_r/k_r)=1.
\]
This completes the proof.
\end{proof}

\begin{lemma}\label{exist}
There exist infinitely many $(r+1)$-tuples $(p_0,\ldots,p_r)$ of prime numbers satisfying Assumptions I--III.
Moreover, for each such tuple, there exists a cyclic field $k$ of degree $p$ contained in $C_0\cdots C_r$ such that all the primes $p_0,\ldots,p_r$ are ramified in $k/\Q$ and $p$ is inert in $k/\Q$.
\end{lemma}

\begin{proof}
By Dirichlet's theorem on arithmetic progressions, there exist infinitely many prime numbers $p_0$ with $p_0\equiv 5\pmod 8$ if $p=2$ and $p_0\equiv p+1\pmod{p^2}$ if $p$ is odd.
Such primes satisfy Assumption I for $i=0$.
Since $U_0=0$, Assumption II is also satisfied for $i=0$.
For an integer $0\leq n\leq r-1$, assume that there exist prime numbers $p_0,\ldots,p_n$ satisfying Assumptions I--III for $0\leq i\leq n$.
We will show that there exist infinitely many prime numbers $p_{n+1}$ such that $(p_0,\ldots,p_n,p_{n+1})$ also satisfies Assumptions I--III for $0\leq i\leq n+1$.
Put
\[
M_{n+1}:=B_{n+1}(\sqrt[p]{E_{n+1}}),\qquad V_{n+1}:=\G{M_{n+1}}{B_{n+1}}.
\]
We note that $M_{n+1}/\Q$ is a Galois extension.
We claim that the natural map $U_{n+1}\to B_{n+1}^\times/(B_{n+1}^\times)^p$ is injective.
If $p=2$, we have $B_{n+1}=\Q_{n+1}(\sqrt{-1})$, and hence $\Q_{n+1}^\times\cap(B_{n+1}^\times)^2=\langle-1\rangle(\Q_{n+1}^\times)^2$.
Thus $E_{n+1}\cap(B_{n+1}^\times)^2=\langle-1\rangle E_{n+1}^2$, which proves the injectivity.
If $p$ is odd, the degree of $B_{n+1}/\Q_{n+1}$ is $p-1$, which is prime to $p$.
Hence, by taking norms, we have $\Q_{n+1}^\times\cap(B_{n+1}^\times)^p=(\Q_{n+1}^\times)^p$.
Thus $E_{n+1}\cap(B_{n+1}^\times)^p=E_{n+1}^p=\langle-1\rangle E_{n+1}^p$, which proves the injectivity.
By Lemma~\ref{unit} (1), $U_{n+1}\simeq I_{\Gamma_{n+1}}$, and hence $\Dp U_{n+1}^{\Gamma_{n+1}}\leq 1$.
We identify $\Gamma_{n+1}$ with $\G{B_{n+1}}{\Q(\zeta_{2p})}$.
By Kummer duality, we have an isomorphism
\[
\Phi:V_{n+1}\overset{\sim}{\longrightarrow}\operatorname{Hom}(U_{n+1},\F_p)
\]
of $\F_p[\Gamma_{n+1}]$-modules.
Hence, by duality, we have
\[
\Dp V_{n+1}/I_{\Gamma_{n+1}}V_{n+1} =\Dp U_{n+1}^{\Gamma_{n+1}}\leq 1.
\]
Thus $V_{n+1}$ is cyclic by Nakayama's lemma over $\F_p[\Gamma_{n+1}]$.
We claim that the maximal abelian subextension of $M_{n+1}/\Q$ is $B_{n+1}/\Q$.
If $p=2$, we have $M_{n+1}=\Q_{n+1}(\sqrt{E_{n+1}})$.
It follows from the proof of Lemma~\ref{unit} (1) and Kummer duality that
\[
\G{M_{n+1}}{\Q_{n+1}}
\simeq\operatorname{Hom}(E_{n+1}/E_{n+1}^2,\F_2)
\simeq\F_2[\Gamma_{n+1}]
\]
as $\F_2[\Gamma_{n+1}]$-modules.
By Kummer duality, the subgroup of $E_{n+1}/E_{n+1}^2$ corresponding to the maximal abelian subextension of $M_{n+1}/\Q$ is contained in $(E_{n+1}/E_{n+1}^2)^{\Gamma_{n+1}}$.
Hence we find that the maximal abelian subextension of $M_{n+1}/\Q$ is $\Q_{n+1}(\sqrt{-1})/\Q$, since $(E_{n+1}/E_{n+1}^2)^{\Gamma_{n+1}}=\langle-1 \bmod E_{n+1}^2\rangle $ as seen in the proof of Lemma~\ref{unit} (1).
Since $B_{n+1}=\Q_{n+1}(\sqrt{-1})$, the claim follows.
If $p$ is odd, complex conjugation acts trivially on $E_{n+1}$, but it acts by inversion on $\langle\zeta_p\rangle$.
Hence it follows from Kummer duality that complex conjugation acts on $V_{n+1}$ by inversion.
On the other hand, complex conjugation acts trivially on the Galois group over $B_{n+1}$ of the maximal abelian subextension of $M_{n+1}/\Q$.
Since $p$ is odd, this Galois group is trivial, which proves the claim.
Since $B_{n+2}C_0\cdots C_n/\Q$ is abelian, by the above claim, we have
\[
M_{n+1}\cap B_{n+2}C_0\cdots C_n=B_{n+1}.
\]
We see that the fields $M_{n+1},B_{n+2},B_{n+1}C_0,\ldots,B_{n+1}C_n$ are linearly disjoint over $B_{n+1}$, since the conductors of $B_{n+2},C_0,\ldots,C_n$ are pairwise prime to one another.
Therefore, by the Chebotarev density theorem, we can choose infinitely many local degree one primes $\mathfrak{P}$ of $B_{n+1}$ such that $(\mathfrak{P},B_{n+1}C_n/B_{n+1})$ generates
\[
\G{B_{n+1}C_n}{B_{n+1}}\simeq\G{C_n}{\Q}\simeq\F_p
\]
and $(\mathfrak{P},B_{n+1}C_i/B_{n+1})=1$ for $0\leq i\leq n-1$, and that $(\mathfrak{P},B_{n+2}/B_{n+1})\neq 1$.
Furthermore, we can choose infinitely many such $\mathfrak{P}$ so that $(\mathfrak{P},M_{n+1}/B_{n+1})=1$ if $n+1<r$ and $(\mathfrak{P},M_{n+1}/B_{n+1})$ generates $V_{n+1}$ over $\F_p[\Gamma_{n+1}]$ if $n+1=r$.
Let $p_{n+1}$ be the rational prime below $\mathfrak{P}$.
We may assume that $p_{n+1}$ is different from $p,p_0,\ldots,p_n$.
It follows from our choice of $\mathfrak{P}$ that Assumptions I and III are satisfied for $p_{n+1}$.
Since $p_{n+1}$ splits completely in $B_{n+1}/\Q$, the kernel of the map in Assumption II is
\[
\bigcap_{\gamma\in\G{B_{n+1}}{\Q}}
\Ker \left(\Phi((\gamma\mathfrak{P},M_{n+1}/B_{n+1}))\right).
\]
By our choice of $\mathfrak{P}$, all these Artin symbols are trivial if $n+1<r$.
If $n+1=r$, they generate $V_{n+1}$ over $\F_p$.
Hence the above intersection is $U_{n+1}$ if $n+1<r$ and is trivial if $n+1=r$.
Thus Assumption II is also satisfied.
It follows from our choice of $\mathfrak{P}$ and the inductive hypothesis that $(p_0,\ldots,p_n,p_{n+1})$ also satisfies Assumptions I--III for $0\leq i\leq n+1$, which completes the proof of the first assertion by induction.

Next, we prove the second assertion.
If $p=2$, put $k=\Q(\sqrt{p_0\cdots p_r})$.
Since $p_i \equiv 1 \pmod 4$ for $0 \leq i \leq r$ by Assumption I, we have $C_i = \Q(\sqrt{p_i})$.
Hence $k$ is contained in $C_0\cdots C_r$ and the discriminant of $k$ is $p_0\cdots p_r$.
Since $p_0 \equiv 5 \pmod 8$ and $p_i \equiv 1 \pmod 8$ for $1 \leq i \leq r$ by Assumption I, we see that $2$ is inert in $k/\Q$.
Suppose next that $p$ is odd.
Put $u_r := p \varpi_r^{-p^r} \in E_r$, where $\varpi_r$ is defined in the proof of Lemma~\ref{unit} (1).
Since $r\geq 1$, $u_r$ and $p$ have the same class in $\Q_r^\times/(\Q_r^\times)^p$, which is nontrivial as seen in the proof of Lemma~\ref{unit} (1).
It follows from Assumptions I and II that the reduction of $u_r$ at some prime of $\Q_r$ lying over $p_r$ is not a $p$-th power in $\F_{p_r}$.
Since $p=u_r\varpi_r^{p^r}$ and $\varpi_r$ is a unit at this prime, we have
\[
p^{(p_r-1)/p}\not\equiv 1\pmod{p_r}.
\]
Hence $p$ is inert in $C_r/\Q$.
For each $0\leq i\leq r$, let $\chi_i$ be a Dirichlet character of order $p$ and conductor $p_i$ corresponding to $C_i$.
Since $\chi_r(p)\neq 1$ and $p$ is odd, we can choose $a_i\in\F_p^\times$ for $0\leq i\leq r$ such that $\prod_{i=0}^r\chi_i(p)^{a_i}\neq 1$.
Let $k$ be the cyclic field corresponding to the character $\prod_{i=0}^r\chi_i^{a_i}$.
Then $k$ is contained in $C_0\cdots C_r$ and has conductor $p_0\cdots p_r$.
Hence all the primes $p_0,\ldots,p_r$ are ramified in $k/\Q$.
Moreover, since $\prod_{i=0}^r\chi_i(p)^{a_i}\neq 1$, we see that $p$ is inert in $k/\Q$.
This completes the proof.
\end{proof}

\begin{proof}[Proof of Theorem~\ref{th}]
Fixing $p_0,\ldots,p_{r-1}$ and varying $p_r$, we obtain infinitely many fields $k$ with distinct conductors $p_0\cdots p_r$ by Lemma~\ref{exist} and its proof.
Each such field is totally real.
It follows from Lemma~\ref{relation} (2) and Lemma~\ref{cap} that
\[
(\mathfrak{p}_n\mathcal{O}_{k_r},L_r/k_r)=1
\]
for any $1\leq n\leq r$.
Hence $A_0$ capitulates in $k_r$ and $\Dp A_0/pA_0=r$ by Lemma~\ref{class} (3).
Since $p$ is inert in $k/\Q$, the unique prime of $k$ lying above $p$ is totally ramified in $k_\infty/k$.
Therefore we conclude that $\lambda_p(k)=\mu_p(k)=0$ by Greenberg's theorem \cite[Theorem~1]{Gre76}.
Thus we have completed the proof of Theorem~\ref{th}.
\end{proof}

\section{Examples}

We give examples of Theorem~\ref{th}.
Let $\rho_i$ denote the map in Assumption II.
For $p=2$, let $\eta_i$ be as in the proof of Lemma~\ref{unit} (1).
For odd $p$, let $\varpi_i$ and $u_r$ be as in the proofs of Lemmas~\ref{unit} (1) and \ref{exist}, respectively.
The following lemmas are useful for verifying Assumption II.

\begin{lemma}\label{zero}
Assume that Assumption I holds.
For $0\leq i \leq r-1$, let $\gamma_i$ be a generator of $\Gamma_i$.
Then $\rho_i=0$ if and only if the reduction of $\eta_i$ (if $p=2$) or $\varpi_i^{\gamma_i-1}$ (if $p$ is odd) is a $p$-th power at any prime of $\Q_i$ above $p_i$.
\end{lemma}

\begin{proof}
By the proof of Lemma~\ref{unit} (1), $U_i$ is generated over $\F_p[\Gamma_i]$ by the classes of $\eta_i$ and $\varpi_i^{\gamma_i-1}$ for $p=2$ and odd $p$, respectively.
Since $\rho_i$ is an $\F_p[\Gamma_i]$-homomorphism, the assertion follows.
\end{proof}

\begin{lemma}\label{criterion}
Assume that Assumption I holds.
Fix a prime $\mathfrak P$ of $\Q_r$ above $p_r$.
If $p=2$, then $\Ker\rho_r=0$ if and only if $ 1+\sqrt2 \bmod\mathfrak P\notin(\kappa_{\mathfrak P}^{\times})^2$.
If $p$ is odd, then $\Ker\rho_r=0$ if and only if $p^{(p_r-1)/p}\not\equiv1\pmod{p_r}$.
\end{lemma}

\begin{proof}
By Lemma~\ref{unit} (1), $U_r^{\Gamma_r}$ is one-dimensional and is contained in any nonzero submodule of $U_r$.
Since $\rho_r$ is an $\F_p[\Gamma_r]$-homomorphism, $\Ker\rho_r=0$ if and only if $\rho_r(U_r^{\Gamma_r})\ne0$.
If $p=2$, we regard $U_1$ as a submodule of $U_r$ by Lemma~\ref{unit} (3).
Since $\dim_{\F_2}U_1=1$, we have
\[
U_r^{\Gamma_r}=U_1
=\left\langle\eta_1 \bmod \langle-1\rangle E_r^2 \right\rangle,
\]
where $\eta_1=1+\sqrt2$.
If $p$ is odd, $u_r$ and $p$ have the same class in $\Q_r^\times/(\Q_r^\times)^p$, which is nontrivial as seen in the proof of Lemma~\ref{unit} (1).
Since the class of $u_r$ in $U_r$ is nontrivial and fixed by $\Gamma_r$, we have
\[
U_r^{\Gamma_r}=\langle u_r\bmod E_r^p\rangle.
\]
Since $\Gamma_r$ fixes $\rho_r(U_r^{\Gamma_r})$ and acts transitively on the primes above $p_r$, it suffices to check whether the reduction of $\eta_1$ (if $p=2$) or $u_r$ (if $p$ is odd) at $\mathfrak P$ is a $p$-th power.
For odd $p$, the assertion follows from
\[
u_r^{(p_r-1)/p}\equiv p^{(p_r-1)/p}\pmod{\mathfrak P}.
\]
This completes the proof.
\end{proof}

In the following examples, we verify Assumption II using Lemmas~\ref{zero} and \ref{criterion}, and Assumptions I and III by congruences.
By using \texttt{PARI/GP} \cite{PARI}, we obtain the following two examples.

\begin{example}\label{ex2}
Let $p=2$, $r=5$, and
\[
(p_0,p_1,p_2,p_3,p_4,p_5) =(5, 137, 3761, 118369, 1655128129, 108929).
\]
These primes satisfy Assumptions I--III.
Put $k=\Q(\sqrt{p_0\cdots p_5})$.
By Lemma~\ref{class} (3) and the proof of Theorem~\ref{th}, we have
\[
A_0\simeq(\Z/2\Z)^{\oplus5}, \qquad \lambda_2(k)=\mu_2(k)=0.
\]
Moreover, $k$ has an infinite $2$-class field tower.
We prove this assertion.
Put $K:=kC_0$, where $C_0=\Q(\sqrt{p_0})$.
We see that $K/k$ is an unramified quadratic extension.
By Assumption III, $p_1$ is inert in $C_0/\Q$ and $p_2,\ldots,p_5$ split completely in $C_0/\Q$.
Hence exactly nine primes of $C_0$ are ramified in $K/C_0$.
Let $G:=\G{K}{C_0}$ and $E_{C_0}$ be the unit group of $C_0$.
Let $A(C_0)$ and $A(K)$ be the $2$-primary parts of the ideal class groups of $C_0$ and $K$, respectively.
Since $\#A(C_0)=1$, by the genus formula \cite[Theorem 1]{Lem13}, we have
\[
\#A(K)^G =\frac{2^8}{(E_{C_0}:E_{C_0}\cap N_{K/C_0}(K^\times))}.
\]
Since $K/C_0$ is ramified only at primes of $C_0$ lying above $p_1,\ldots,p_5$, all of which are congruent to $1$ modulo $4$, the Hasse norm principle gives $-1\in N_{K/C_0}(K^\times)$.
Hence
\[
(E_{C_0}:E_{C_0}\cap N_{K/C_0}(K^\times)) \leq (E_{C_0}:\langle-1\rangle E_{C_0}^2)=2.
\]
Since $\#A(C_0)=1$, we see that $A(K)^G$ is an elementary abelian $2$-group.
Thus
\[
\D A(K)/2A(K)\geq 7>2+2\sqrt{5}.
\]
By the theorem of Golod and Shafarevich \cite[Theorem (10.10.5)]{NSW}, $K$, and hence $k$, has an infinite $2$-class field tower.
\end{example}

\begin{example}\label{ex3}
Let $p=3$, $r=3$, and
\[
(p_0,p_1,p_2,p_3)=(7, 991, 36880003, 811).
\]
These primes satisfy Assumptions I--III.
Let $k$ be a cyclic cubic field as in Lemma~\ref{exist}.
By Lemma~\ref{class} (3) and the proof of Theorem~\ref{th}, we have
\[
A_0\simeq(\Z/3\Z)^{\oplus3},
\qquad \lambda_3(k)=\mu_3(k)=0.
\]
\end{example}

\bigskip
\begin{acknowledgements}
The second author would like to thank his supervisor, Prof.\ Yasushi Mizusawa, for reading the manuscript and providing valuable comments.
\end{acknowledgements}

\bigskip
\begin{useofai}
The second author used ChatGPT (OpenAI, GPT-6) to improve the language of the manuscript and reviewed all suggested revisions.  
\end{useofai}





\medskip

\noindent
Manabu Ozaki,\par\noindent
Department of Mathematics, School of Fundamental Science and Engineering,\par\noindent
Waseda University,\par\noindent
3-4-1, Ohkubo, Shinjuku-ku, Tokyo, 169-8555, Japan\par\noindent
e-mail:\ \verb+ozaki@waseda.jp+\par\medskip\medskip\medskip

\noindent
Yuito Saito,\par\noindent
Department of Mathematics,\par\noindent
Rikkyo University,\par\noindent
3-34-1, Nishi-Ikebukuro, Toshima-ku, Tokyo, 171-8501, Japan\par\noindent
e-mail:\ \verb+ysaito.rmath@gmail.com+

\end{document}